\documentclass[11pt,reqno,letterpaper]{amsart}
\usepackage[T1]{fontenc}
\usepackage{lmodern,microtype}
\usepackage[letterpaper,textwidth=6.15in,textheight=8.82in,centering,headheight=14pt,headsep=15pt]{geometry}
\usepackage{amsmath,amssymb,mathtools,booktabs,array,enumitem,xurl}
\usepackage{xcolor}
\usepackage[bookmarksnumbered]{hyperref}
\usepackage{bookmark}
\definecolor{citeink}{HTML}{16465D}
\hypersetup{colorlinks,linkcolor=citeink,urlcolor=citeink,citecolor=citeink,
 pdftitle={Fibers, monodromy and lifts of plane Jacobian counterexamples over finite fields},pdfauthor={Shuhong Gao},
 pdfsubject={Plane Keller maps in positive characteristic},
 pdfkeywords={Jacobian conjecture, finite fields, monodromy, lifting}}
\setlist{leftmargin=1.7em,itemsep=2pt,topsep=4pt}
\newcommand{\A}{\mathbb A}
\newcommand{\PP}{\mathbb P}
\newcommand{\F}{\mathbb F}
\newcommand{\kk}{\overline{\F}_q}
\newcommand{\dd}{\mathrm d}
\newcommand{\ord}{\operatorname{ord}}
\newcommand{\Jac}{\operatorname{Jac}}
\newtheorem{theorem}{Theorem}[section]
\newtheorem{proposition}[theorem]{Proposition}
\newtheorem{corollary}[theorem]{Corollary}

\title[Plane Jacobian counterexamples over finite fields]{Fibers, monodromy and lifts of plane Jacobian counterexamples over finite fields}
\author{Shuhong Gao}
\address{School of Mathematical and Statistical Sciences, Clemson University,
Clemson, SC 29634-0975, USA}
\email{sgao@clemson.edu}
\thanks{AI Use Disclosure: The main ideas and framework are due to the author. Codex assisted in developing the proofs, in exact verification, in the writing and revision of the paper.}
\begin{document}
\begin{abstract}
For each prime power $q$ we study a plane Keller map $F_q$ of
geometric degree $D=q^2-q+1$ in the family of Borisov, Gabber
and Vasiu. We determine its fibers and finite completion.
It takes $(q-1)^2+1$ values on $\F_q^2$. On every nonzero
level of its first coordinate the geometric monodromy group
is $A_D$ for $q>2$ and $S_3$ for $q=2$. We determine the
distribution of rational fiber sizes over extensions, with
an error uniform in the level. The limiting image proportions
in odd and even extension degrees differ precisely when
$q\equiv3\pmod4$. For Mondello's binary example we give an
exact formula over every extension. In arbitrary dimension we
give a finite test for extending a prescribed polynomial map
of Jacobian determinant one modulo $p^r$ to higher powers of $p$
while preserving its determinant. The test determines the
last attainable precision or yields compatible lifts to all
precisions. The latter occurs for $F_q$ exactly when $q>2$.
No $F_q$ admits a determinant-one polynomial lift to characteristic
zero preserving its maximum degree.
\end{abstract}
\maketitle

\section{Introduction}\label{sec:example}

A \emph{Keller map} over a field $k$ is a polynomial self-map
of affine space whose Jacobian determinant is a nonzero
constant. Its \emph{geometric degree} is the degree of the
extension of rational function fields induced by the map.
The Jacobian conjecture in characteristic zero
\cite{Keller,BCW} asks whether every such map has a polynomial
inverse. In dimension two this question remains open.

In July 2026 Alp\"oge~\cite{Alp} announced a counterexample over
$\mathbb C$ in dimension three. His map has geometric degree
three. Its determinant is $-2$, and three distinct rational
points have the same image \cite{AFP,Gao}. Gallagher
\cite{Gallagher} constructed three-dimensional examples of
every geometric degree at least three. Speyer \cite{Speyer}
explained the construction using the tangent lines of a plane
curve. Gao \cite[Parts~I--II]{Gao} extended this construction
to direction fields on hypersurfaces and gave examples in
dimensions four and five that remain inequivalent to stabilized
members of Gallagher's family even after adjoining further
identity coordinates.

In characteristic $p>0$ the map $(x-x^p,y)$ already has
determinant one and identifies distinct points. Its field
extension is separable of degree $p$. Adjamagbo
\cite[Conjecture~3.1]{Adj} asked whether invertibility follows
when the geometric degree is prime to $p$.
Huq-Kuruvilla \cite{HK} constructed a counterexample to this
stronger assertion in characteristic two. Mondello
\cite[Theorem~1.2 and Section~10]{Mond} obtained a plane
example of degree three from that construction.
Borisov, Gabber and Vasiu \cite[Theorem~28.6]{BGV} gave
families of plane examples in arbitrary positive characteristic.

\subsection{The family}
Fix $q=p^r$ with $r\ge1$. We study the following
specialization of \cite[Theorem~28.6(2.e)]{BGV}.
Put $D=q^2-q+1$ and $E=(q-1)^2=D-q$, and define
\begin{equation}\label{eq:formula}
\begin{aligned}
   t&=x+x^q y,  & z&=xt,\\
   P&=t+z^q,   & Q&=y+t z^{q(q-1)} .
\end{aligned}
\end{equation}
We write $F_q=(P,Q)$. The polynomials have coefficients in
$\F_p$. In studying $F_q$ over $\F_{q^n}$, we keep the
exponents in~\eqref{eq:formula} fixed.

\begin{theorem}[Specialization of {\cite[Theorem~28.6]{BGV}}]\label{th:basic}
Over every field $k$ of characteristic $p$ the map $F_q$ satisfies
\[
   \det\Jac F_q=1,\qquad
   [k(x,y):k(P,Q)]=D\equiv1\pmod p .
\]
The extension is separable. The prime-field points satisfy
$F_q(0,-1)=F_q(-1,0)=(0,-1)$. Thus no extension of
the constants makes $F_q$ a polynomial automorphism.
\end{theorem}

For the determinant, formal differentiation gives
\[
 \dd P=\dd t=\dd x+x^q\dd y,\qquad
 \dd Q=\dd y+z^{q(q-1)}\dd t,\qquad
 \dd P\wedge\dd Q=\dd x\wedge\dd y .
\]
The two points in the theorem have $(t,z)=(0,0),(-1,1)$,
respectively. Section~\ref{sec:field} gives a direct proof of
the degree formula.

To identify the specialization, denote the parameter called
$q$ in \cite{BGV} by $q_0$. In their notation take
\[
 l=m=q/p,\qquad r_{\rm BGV}=j=1,\qquad s=q-1,\qquad
 q_0=m s,\qquad \delta=-1 .
\]
Indeed $pl=pm=q$, $p q_0=q(q-1)$ and $(-1)^{q-1}=1$ in $k$.
Their $q_1$ is zero, $i_0=r$ and $m\le(p^{i_0}-1)l$.
Their theorem gives the degree and the criterion for geometric
surjectivity. The case $q=2$ is Mondello's map.
Even the first polynomial has degree $q(q+2)>p$, so these
examples lie outside the range of polynomial degrees below $p$
discussed by Lang~\cite[Section~1]{Lang}.

\subsection{Questions and results}
The failure of invertibility suggests two questions. How
large is the image of a fixed example over successive finite
extensions? Which aspects of the example persist on lifting
its coefficients towards characteristic zero?

For the first question it matters whether a point has no
geometric preimage or has preimages defined only over a larger
field. It also matters that a bijection on rational points
alone need not have a polynomial inverse. For example,
$(x+x^q-x^{q^2},y)$ acts as the identity on $\F_q^2$ and
has determinant one. Restricting the first inverse identity
to $y=0$ would give a polynomial left inverse to a polynomial
of degree $q^2$.

We give the following results.
\begin{itemize}
\item \emph{Fibers and boundary.} The map takes $(q-1)^2+1$
values on $\F_q^2$. The only multiple rational fiber consists of
two intersecting lines of rational points. Over the algebraic closure
precisely three values are omitted for $q=2$ and none for $q>2$.
We construct the finite completion by adding a single line,
compute the genus of $Q=0$ and determine the wild ramification
on $P=a$ for $a\ne0$ (Sections~\ref{sec:prime}--\ref{sec:wild}).

\item \emph{Value sets over extensions.} For $q=2$ an elementary
trace sum gives the exact image size for every $n$
(Theorem~\ref{th:binary}). For general $q$ the pole orders
$q$ and $(q-1)^2$ imply primitivity of the monodromy action on
each nonzero level. The small support of a local subgroup then
forces the alternating group. We compute the arithmetic sign,
including in characteristic two (Theorem~\ref{th:groups}).
Cohen's distribution theorem~\cite{Cohen} then gives the
frequencies of all factorization patterns and hence of all
rational fiber sizes (Theorem~\ref{th:limit}).
For $q=3$ the image proportion tends to $19/30$ along odd $n$
and $53/84$ along even $n$.

\item \emph{Lifting.} An integral equation in the coefficients
of the highest form rules out degree-preserving polynomial
lifts of every $F_q$ (Theorem~\ref{th:strong}). With the degree
allowed to vary, we give a necessary and sufficient condition
for an arbitrary plane pair to lift with determinant one to any
specified precision (Theorem~\ref{th:lift}). A single precision,
explicit in the degrees, detects liftability to all precisions.
Theorem~\ref{th:many} determines in any dimension the last
precision attainable from a prescribed lift, possibly infinity.
We linearize integral equations obtained by dividing
the coefficients of the determinant error. We relate this test
to the notion of degeneracy in~\cite{MSS}.
For $F_q$ compatible lifts exist to all precisions if and
only if $q>2$.
For any such $F_q$, a degree bound independent of the
precision would produce a polynomial counterexample over $\mathbb C$ in dimension two.
The bound obtained here grows with the precision.
\end{itemize}

\section{A rational coordinate and the degree}\label{sec:field}

We use an elementary degree calculation twice. If $K$ is a field,
$Z$ is transcendental over $K$, and $U,V\in K[Z]$ are coprime
with $U/V$ nonconstant, then
\begin{equation}\label{eq:degree}
   [K(Z):K(U/V)]=\max(\deg U,\deg V).
\end{equation}
Indeed $U(X)-YV(X)$ is linear in $Y$. A proper factorization in
$K[X,Y]$ would have a nonconstant factor in $K[X]$ dividing both
coefficients. Hence the polynomial is irreducible there and in
$K(Y)[X]$ by Gauss's lemma. The element $U/V$ is transcendental
over $K$ since $Z$ is algebraic over $K(U/V)$. Sending $Y$ to
$U/V$ proves the formula. For instance, over $K=k(y)$ the polynomial
$X-X^p$ gives the degree $p$ in Section~\ref{sec:example}.

\begin{proof}[Completion of the proof of Theorem~\ref{th:basic}]
In the function field we can recover the source from $P,z$ by
\begin{equation}\label{eq:return}
   t=P-z^q,\qquad x=z/t,\qquad y=(t-x)/x^q .
\end{equation}
Thus $k(x,y)=k(P,z)$ and $P,z$ are algebraically independent.
Multiplying the expression for $Q$ by $z^q=x^qt^q$ gives
\begin{equation}\label{eq:elim}
  z^q Q=(t-x)t^q+t z^{q^2}=tP^q-z t^{q-1}.
\end{equation}
As a polynomial in $z$ over $k(P)$ the right hand side has constant
term $P^{q+1}$ and degree $1+q(q-1)=D$. The leading coefficient
is $-1$ and $D>q$. There is no cancellation with $z^q$.
Apply~\eqref{eq:degree} with $K=k(P)$. The inseparable degree is
a power of $p$ dividing $D$, so is one.
\end{proof}

\section{The value set over the defining field}\label{sec:prime}

We now evaluate the polynomials as functions on $\F_q^2$.
The following simplifications are identities of functions on
this finite set. The determinant in Theorem~\ref{th:basic} was
computed in the polynomial ring.

\begin{proposition}\label{pr:count}
On $\F_q^2$ the rational fiber above $(0,-1)$ is
\[
 F_q^{-1}(0,-1)(\F_q)=\{(x,y)\in\F_q^2:x=-1\ \text{or}\ y=-1\}.
\]
Every other attained value has one rational preimage. The image is
\[
  \{(0,-1)\}\ \cup\
  \{(a,b)\in\F_q^2 : b\ne-1,\ a+b+1\ne0\}.
\]
It has $(q-1)^2+1$ elements, leaving $2q-2$ omitted values.
\end{proposition}

\begin{proof}
At rational points $t=x(1+y)$ and $P=t+xt$. Also
$Q=y+t$ since $z^{q(q-1)}=1$ if $z\ne0$, while $z=0$
forces $t=0$. Thus for $a=P$ and $b=Q$ we have
\begin{equation}\label{eq:points}
   b+1=(1+x)(1+y),\qquad a=x(b+1).
\end{equation}
If $b=-1$ this gives precisely the claimed pair of lines, with
$q+q-1$ points. Otherwise $x=a/(b+1)$ is forced, and a solution
exists exactly when $x\ne-1$. In this case
$y=(b+1)/(1+x)-1$. There are $q-1$ choices for $b$ in this
second case and $q-1$ choices for $a$ at each such $b$.
\end{proof}

For $q=2$ one can write the entire map on the prime field in one
line,
\[
  (0,0)\longmapsto(0,0),\qquad
  (0,1),(1,0),(1,1)\longmapsto(0,1).
\]
Of the two missing rational values, only one remains missing
over the algebraic closure (Section~\ref{sec:extensions}).

\section{Geometric fibers}\label{sec:fibers}

For the rest of this section work over an algebraically closed field
$k$ of characteristic $p$. All affine fibers are reduced. In fact
the determinant calculation gives an \'etale map by the Jacobian
criterion. Equivalently, at a point of a fiber the linear parts of
$P-a,Q-b$ span the cotangent space, so these two polynomials
generate the maximal ideal locally by Nakayama's lemma.

\begin{theorem}\label{th:fibers}
The geometric fibers of $F_q$ have the following cardinalities.
\[
\begin{array}{@{}lll@{}}
\toprule
\text{Condition on the target} &\text{Additional condition}&
\text{Number of points}\\
\midrule
 b\ne0 &\text{all }a&D\\
 b=0,\ a=0 & &1\\
 b=0,\ a\ne0 &q>2&E\\
 b=0,\ a\ne0 &q=2,\ a^3\ne1&1\\
 b=0,\ a\ne0 &q=2,\ a^3=1&0\\
\bottomrule
\end{array}
\]
In particular the only geometrically omitted values in the entire
family occur for $q=2$. They are $(a,0)$ with $a^3=1$,
as in \cite[Theorem~28.6(2.c)]{BGV}.
\end{theorem}

\begin{proof}
First suppose $a\ne0$. Either $z=0$ or $t=0$ would force both
to vanish and give $a=0$. Put $T=a-Z^q$ and form the polynomial
\begin{equation}\label{eq:H}
   H_{a,b}(Z)=a^q T-Z T^{q-1}-bZ^q .
\end{equation}
Its roots with $Z T\ne0$ correspond bijectively to the affine
fiber. In one direction use~\eqref{eq:elim}. In the other use
\eqref{eq:return} with $P=a$ and $z=Z$, and then
\eqref{eq:elim} recovers $Q=b$. The constant term of $H_{a,b}$
is $a^{q+1}$, its degree is $D$, and
\[
       H'_{a,b}(Z)=-T^{q-1}.
\]
For $b\ne0$ no root has $T=0$, so there are $D$ admissible
simple roots. For $b=0$ remove the factor $T$ and solve
\[
       a^q=Z(a-Z^q)^{q-2}.
\]
When $q>2$ this equation has degree $E$ and all its roots
are admissible and simple. When $q=2$ its unique candidate
$Z=a^2$ is inadmissible precisely when $a=a^4$.

It remains to treat $a=0$. If $z=0$, then $t=0$ and $y=b$.
This gives $(0,b)$ and also the solutions with $x\ne0$ of
$1+b x^{q-1}=0$. The latter contribute $q-1$ points for
$b\ne0$ and none for $b=0$. If $z\ne0$ then $t=-z^q$ and
\eqref{eq:elim} reads $b=-z^E$. There are $E$ solutions
when $b\ne0$, since $p\nmid E$, and none otherwise.
The count for $a=0$, $b\ne0$ is $1+(q-1)+E=D$.
\end{proof}

\subsection{A fixed map over extensions}\label{sec:extensions}

Let $K=\F_{q^n}$. For $a\in K^\times$ and $b\in K$ we have
\[
 \# F_q^{-1}(a,b)(K)
   =\deg\gcd(H_{a,b},Z^{q^n}-Z)-{\bf1}_{b=0}.
\]
Indeed the gcd counts each rational root once. Zero is never
a root, and the unique $\alpha\in K$ with $\alpha^q=a$ satisfies
$H_{a,b}(\alpha)=-ab$. Thus exactly one root must be discarded
when $b=0$, even for $q=2$ and $a^3=1$, when it is a triple
root. All other roots counted by the gcd give one point each
by~\eqref{eq:return}.
For $a=0$ the origin case and the two binomial equations in the
proof give the count directly. In particular the fiber above
$(0,-1)$ has
\[
    q+\gcd(E,q^n-1)
\]
rational points over $\F_{q^n}$. It has all $D$ points precisely
when $q-1$ divides $n$, since
$(q^n-1)/(q-1)\equiv n\pmod{q-1}$.

For $q=2$ the polynomials in~\eqref{eq:formula} expand to
\[
 \begin{aligned}
   P&=x+x^2y+x^4+x^6 y^2,\\
   Q&=y+x^5+x^6y+x^7y^2+x^8y^3 .
 \end{aligned}
\]
The polynomial degrees are $8,11$ and the geometric degree is
three. The exponent $7$ in $x^7y^2$ follows from
$t z^2=x^2(x+x^2y)^3$. The display in
\cite[Example~28.8, v1]{BGV} has $x^6y^2$ at this spot.
That substitution would change the determinant to $1+x^8y^2$.
We use the general formula of their Theorem~28.6, which agrees
with~\cite[Theorem~1.2]{Mond}.

On $P=1$ we have $z\ne0,1$ and
\[
       Qz^2=(1+z)^3 .
\]
Thus $(1,0)$ is absent over every extension, whereas the points
above $(1,1)$ correspond to the roots of $Z^3+Z+1$. This
cubic has no root over $\F_2$, hence is irreducible. All three
preimages occur over $\F_{2^n}$ when $3\mid n$, and none otherwise.
The number of geometrically omitted values defined over $\F_{2^n}$
is $\gcd(3,2^n-1)$ by Theorem~\ref{th:fibers}. 

\section{An exact formula for the binary example}\label{sec:binary}

Keep $q=2$ in~\eqref{eq:formula} and let $K=\F_{2^n}$, of size $M$.
Proposition~\ref{pr:count} applied with $q=M$ counts the image of
$F_M$. Here we count the image of the fixed map $F_2$.

\begin{theorem}\label{th:binary}
Put $\lambda=\gcd(3,M-1)$ and
\[
  S_n=\begin{cases}
    0 & n\ \text{odd},\\
    -2(-2)^{n/2} & n\ \text{even}.
   \end{cases}
\]
The number of target points in $K^2$ with three preimages in $K^2$ is
\[
    N_3=\frac{M^2+2\lambda-S_n}{6}.
\]
All other fibers on rational points have size zero or one. In particular
\[
  \boxed{\displaystyle
  \# F_2(K^2)=\frac{2M^2-2\lambda+S_n}{3}.}
\]
The proportion of attained values tends to $2/3$ as $n\to\infty$.
\end{theorem}

\begin{proof}
Over $b=0$ there is at most one geometric preimage by
Theorem~\ref{th:fibers}. Elsewhere there are three. If two are
rational, Frobenius fixes the third. Thus an ordered pair of
distinct rational points with equal image lies in a rational triple,
which accounts for six such pairs. Write $L$ for the number of
ordered pairs. Then $L=6N_3$, and the image has $M^2-2N_3$
elements. We count $L$ directly.

\paragraph{Pairs on the same level of $P$.}
For $a=0$ and each $b\ne0$ the three geometric points are
rational by the binomial equations of Section~\ref{sec:fibers}.
This gives $6(M-1)$ ordered pairs. Now let $a\ne0$. The expression
for $b$ in the variable $z$ is
\[
   b_a(z)=a^3/z^2+a^2+a/z+z,\qquad z\ne0,\quad z^2\ne a.
\]
Write the ordered pair of parameters as $(z,wz)$ and put $v=a/z$.
Thus $v,w\in K^\times$ and $w\ne1$. Multiply
$b_a(z)+b_a(wz)=0$ by $w^2/(1+w)$ to obtain
\begin{equation}\label{eq:pair}
   z\big(w^2+(1+w)v^3\big)=vw .
\end{equation}
When the coefficient of $z$ is nonzero this determines $z$,
and hence $a=vz$, uniquely. Conversely these choices give an
ordered pair unless $z^2=a$ or $(wz)^2=a$. The three exclusions
are respectively
\[
    v^3=\frac{w^2}{1+w},\qquad
    v^3=w,\qquad v^3=w^2 .
\]
For the last two, substitute $z=v$ and $z=v/w^2$ in
\eqref{eq:pair}. The three right hand sides are distinct for
$w\ne0,1$. Each of the last two conditions removes $M-1-\lambda$
choices of $(v,w)$, since squaring permutes $K$.

\paragraph{The remaining exclusion.}
In the first condition put $X=w/v$. We must count solutions of
\[
       w^2+w=X^3,\qquad X\ne0 .
\]
Every such solution has $w\ne0,1$ and recovers $v=w/X$.
Write $\operatorname{Tr}_n$ for the trace from $K$ to $\F_2$.
The additive map $w\mapsto w^2+w$ has kernel $\{0,1\}$ and
image the trace-zero subspace. Indeed its image lies in that
subspace, and the trace polynomial is nonzero of degree $M/2$.
The count is therefore $M-2+S$, where
\[
     S=\sum_{X\in K}(-1)^{\operatorname{Tr}_n(X^3)}.
\]
The subtraction removes the two solutions at $X=0$. Consequently
\[
\begin{aligned}
 L&=6(M-1)+(M-1)(M-2)-2(M-1-\lambda)-(M-2+S)\\
 &=M^2+2\lambda-S .
\end{aligned}
\]

\paragraph{Evaluation of the sum.}
When $n$ is odd, cubing permutes $K$, so $S=0$.
Suppose $n=2m$ and set $B=2^m$. In $\F_B$ take $c_0$ of
absolute trace one. A root $\beta$ of $\beta^2+\beta=c_0$
generates $K/\F_B$ and has conjugate $\beta+1$. Write
$X=i+j\beta$ with $i,j\in\F_B$. The relative trace of $X^3$ is
\[
     X^3+(X+j)^3=ji^2+j^2i+(c_0+1)j^3 .
\]
Under the absolute trace of $\F_B$, $ji^2$ can be replaced by
$j^{B/2}i$ by invariance under squaring. For fixed $j$ the sum
over $i$ vanishes unless $j^{B/2}=j^2$, because a nonzero
linear coefficient gives equally many trace values.
Squaring this equation shows that the surviving $j$ are zero
and the cube roots of unity. The former contributes $B$ and
each of the latter contributes $B(-1)^{1+m}$. Hence
\[
   S=B\big(1+\gcd(3,B-1)(-1)^{1+m}\big)=-2(-2)^m .
\]
This proves $S=S_n$ and both counts. The limit follows since
$|S_n|\le2\sqrt M$.
\end{proof}

For example, compare two maps on the same set of $64$ points.
The map $F_2$ has $42$ values over $\F_8$, with eleven triple
fibers and thirty-one singleton fibers. Over the same field
$F_8$ has $50$ values. Its only multiple rational fiber has
fifteen points.

\section{The missing line in the finite completion}\label{sec:normal}

The fiber counts have a uniform geometric explanation. Over the
target plane with coordinates $(a,b)$ the \emph{finite completion}
means the normalization of that plane in $k(x,y)$ via $a=P,b=Q$.
For $q=2$ the translation $Z=w+a^2+b$ gives
\[
 H_{a,b}(w+a^2+b)=w^3+(a^4+a+b^2)w+ab ,
\]
the cubic of \cite[Example~31.2]{BGV}. Its hypersurface still
identifies two points of the source over $a=0$, $b\ne0$, since
$(0,b)$ and $(1/b,b)$ both give $z=0$. The following charts
separate them and describe the normalization for every $q$.

\begin{theorem}\label{th:completion}
Over any field $k$ of characteristic $p$ the finite completion is
a smooth surface $N$ covered by the two affine planes with coordinates
$(x,y)$ and $(s,z)$, glued on $x\ne0$ by
\begin{equation}\label{eq:glue}
   s=1/x,\qquad z=x^2+x^{q+1}y,\qquad
   y=s^{q+1}z-s^{q-1}.
\end{equation}
The extended map $\pi:N\to\A^2_{a,b}$ is finite flat of degree $D$.
The complement of the original plane is the line $s=0$,
mapping by $z\mapsto(z^q,0)$. At the generic point of this line
the ramification index is one, the residue extension is purely
inseparable of degree $q$, and the determinant vanishes to order
$q-1$.
\end{theorem}

\begin{proof}
For a separated model use the closed subscheme of
$\PP^1_{[X:W]}\times\A^2_{y,z}$ given by
\[
    z W^{q+1}=X^2W^{q-1}+X^{q+1}y .
\]
The charts $W\ne0$ and $X\ne0$ give exactly~\eqref{eq:glue},
so $N$ is smooth and integral. On the second chart $t=sz$,
and the map has the regular expressions
\begin{equation}\label{eq:boundary}
   a=sz+z^q,\qquad
   b=s\big(z^D-s^{q-2}+s^q z\big).
\end{equation}
These agree with $P,Q$ where both charts are defined.

To prove finiteness, take the graph in
$\PP^1\times\A^2_{y,z}\times\A^2_{a,b}$. It is closed and lies
over the closed subscheme of the last two factors defined by
\[
  H_{a,b}(z)=0,\qquad y=b-(a-z^q)z^{q(q-1)}.
\]
The two identities hold on the dense original plane and therefore
on $N$. This subscheme is finite over the target since $-H$ is
monic in $z$ and the second equation eliminates $y$.
Projection from the product with $\PP^1$ is proper, so $\pi$ is
proper. Every geometric fiber is finite by
Theorem~\ref{th:fibers} and the formula on $s=0$. Properness
and finite fibers imply finiteness~\cite{Finite}.
Normality and the function field now identify $N$ with the
normalization. The source and target are smooth surfaces and
the map is finite dominant. At closed points both local rings
have dimension two and the fiber has dimension zero. Miracle
flatness~\cite{Flat} applies there, and localization gives
flatness everywhere. The rank is the generic degree $D$.

At $s=0$ the parenthesis in~\eqref{eq:boundary} restricts to
$z^D$ for $q>2$ and to $z^3-1$ for $q=2$. Neither is
identically zero, so $\ord_{s=0} b=1$. The residue field
extension is $k(z)/k(z^q)$. Lastly, on the overlap,
\[
   \dd a\wedge\dd b=\dd x\wedge\dd y
       =-s^{q-1}\dd s\wedge\dd z .
\]
Both sides are regular on the second chart.
\end{proof}

It follows that the exact locus in the target where $F_q$
fails to be finite is the line $b=0$. Away from it the map
already equals its finite completion. If the restriction over
an open set meeting the line were finite, normality would
identify it with the entire normalization over that open set,
contradicting the omitted boundary. Over an algebraically
closed field each fiber above this line acquires just one
boundary point in $N$. Its length equals $D$ minus the number
in Theorem~\ref{th:fibers}, since all original points have
length one. Typically the boundary point has length $q$.
At the origin its length is $D-1$, and at a geometrically
omitted value its length is $D$.

\section{The curve above the exceptional line}\label{sec:curve}

The reduced inverse image of $b=0$ inside the original plane
has more structure than the counts alone suggest. Denote it by
$C=V(Q)$ and put $h=2q-1$. On $C$ consider the polynomial
\[
    u=1+x^q t^{q-1},\qquad a=P=tu.
\]
For a general $a$ the $E$ affine points of this curve are the
points that remain after removing the boundary point of length $q$.

\begin{proposition}\label{pr:kummer}
The functions $(a,u)$ identify $C$ with the affine curve
\begin{equation}\label{eq:kummer}
     u-1=a^h u^E .
\end{equation}
The curve is smooth and geometrically integral. The genus of
its smooth projective model is
\[
     g=\frac{2q-1-c}{2},\qquad
     c=\gcd(3,q-2).
\]
Over the algebraic closure the model adds $1+c$ points to $C$.
\end{proposition}

\begin{proof}
On $C$ we have $y=-t z^{q(q-1)}$. Since $z=xt$,
\[
 x=t+x^q t z^{q(q-1)}
 =t(1+x^{q^2}t^{q(q-1)})=tu^q .
\]
Substitute this into $u-1=x^q t^{q-1}$ to get
$u-1=t^h u^{q^2}=a^h u^E$, using $q^2=h+E$.
Equation~\eqref{eq:kummer} makes $u$ a unit. Its inverse map is
\[
   t=a/u,\qquad x=tu^q,\qquad z=xt,\qquad
   y=-t z^{q(q-1)} .
\]
Indeed $x^q t^{q-1}=u-1$ follows from~\eqref{eq:kummer}, so
$x+x^q y=t u^q-t(u-1)^q=t$. This verifies the inverse
everywhere, including the origin of the original plane.
The derivative in $u$ of $u-1-a^h u^E$ on the curve is
$1-(u-1)/u=1/u$, as $E\equiv1\pmod p$.

Work now over the algebraic closure. The equation
$a^h=(u-1)/u^E$ is Eisenstein at $u=1$ and $p\nmid h$.
It defines a separable covering of the $u$-line of degree $h$.
The equation is primitive in $a$ since $u^E$ and $u-1$ are
coprime, proving geometric integrality. The only places to check
for ramification are $0,1,\infty$, where the orders on the
right are $-E,1,E-1$. At order $m$ the number of places above
is $\gcd(h,m)$, each of index $h/\gcd(h,m)$. To see this, in
the completed local field the unit has an $h$th root by Hensel's
lemma. The equation reduces to $v^h=w^m$ for a local parameter
$w$. Factoring out the common divisor of the exponents gives
that many distinct factors. Each remaining exponent ratio is
in lowest terms, so the denominator forces the full degree of
the corresponding branch by valuation.

Here $\gcd(h,E)=1$ and
$\gcd(h,E-1)=\gcd(2q-1,q(q-2))=\gcd(3,q-2)$.
The points above $0,\infty$ are exactly the omitted ones, since
over the punctured $u$-line the equation gives a smooth finite
cover. Tame Riemann--Hurwitz~\cite{RH} gives
\[
    2g-2=-2h+2(h-1)+(h-c)=h-2-c .
\]
For $q=2$ the order $E-1$ is zero, so the calculation includes
the three unramified points over infinity.
\end{proof}

For example $q=2,3,4,5$ give genera $0,2,3,3$, respectively.
Whenever $\gcd(h,q^n-1)=1$, raising to the $h$th power permutes
$\F_{q^n}$. Equation~\eqref{eq:kummer} then gives
$\#C(\F_{q^n})=q^n-1$ by choosing $u\ne0$ first. This applies
in particular to $n=1$ and agrees with Proposition~\ref{pr:count}.

\section{Wild ramification on the levels of the first coordinate}\label{sec:wild}

Fix $a\ne0$ over an algebraically closed field and let
$\alpha^q=a$. Every such level has wild ramification at $z=0$.
There is also nontrivial tame ramification at infinity for $q>2$
and at $z=\alpha$ for $q=2$, $a^3=1$. When $q=2$ and $a^3\ne1$,
both ramified points are wild.

By~\eqref{eq:return} the curve $P=a$ is the
$z$-line with $0,\alpha$ removed. On its smooth completion
$\PP^1_z$ the function $b=Q$ has degree $D$ and
\[
  b=\frac{a^q(a-z^q)-z(a-z^q)^{q-1}}{z^q},\qquad
  \dd b=-\frac{(a-z^q)^{q-1}}{z^q}\,\dd z .
\]
The local degree at a point is the order of a pulled-back
target parameter. The contribution to the ramification divisor
is the order of the differential of that pulled-back parameter.
Use $1/b$ at the poles and $b$ at $\alpha$.
\[
\begin{array}{@{}lccc@{}}
\toprule
 & z=0 & z=\alpha & z=\infty\\
\midrule
\text{Local degree} & q & q\ \text{or}\ 3 & E\\
\text{Order of the differential} & q & q(q-1) & E-1\\
\bottomrule
\end{array}
\]
In the middle column the exceptional value $3$ replaces $q$ when
$q=2$ and $a^3=1$. Indeed the numerator has a factor
$a-z^q$ and the remaining factor is nonzero at $\alpha$
except in that case, when it has a simple zero.
The poles have orders $q,E$ from the formula for $b$.
At zero, $\dd b$ has order $-q$, so
$\dd(1/b)=-b^{-2}\dd b$ has order $q$. At infinity the
pole order $E$ is prime to $p$, giving order $E-1$ for
$\dd(1/b)$. At $\alpha$ the displayed differential gives
order $q(q-1)$. There are no further contributions.

The sum is $q+q(q-1)+E-1=2D-2$, in agreement with
Riemann--Hurwitz~\cite{RH}. The local degrees alone would give
the wrong sum if one charged $e-1$ at every point of local
degree $e$. Thus even a separable map of degree prime to $p$
can have wild ramification. Over the complex numbers
every local degree contributes precisely $e-1$.

\section{The permutation group on each nonzero level}\label{sec:group}

To count the values of $F_q$ over extensions, fix a level
$P=a$ with $a\ne0$ and let $b$ vary. The two poles in
Section~\ref{sec:wild} have coprime orders. This gives a
particularly short way to rule out a partition of the sheets
into nontrivial blocks.

For a finite field $L$ containing $\F_q$ and $a\in L^\times$,
let $G_a$ and $G_{a,\rm ar}$ be the splitting groups of
$H_{a,b}$ over $\kk(b)$ and $L(b)$, respectively, with $b$
transcendental. They act on the $D$ roots. These are the
geometric and arithmetic monodromy groups on the chosen level.
The generic groups $G,G_{\rm ar}$ are defined in the same
way with $a,b$ algebraically independent, over $\kk(a,b)$
and $\F_q(a,b)$.

\begin{theorem}\label{th:groups}
For $L=\F_{q^n}$ the groups on \emph{every} level $a\in L^\times$ are
\[
\begin{array}{@{}lll@{}}
\toprule
\text{Condition} &G_a&G_{a,\rm ar}\\
\midrule
 q=2&S_3&S_3\\
 q>2,\ q^n\equiv3\pmod4&A_D&S_D\\
 q>2,\ q^n\not\equiv3\pmod4&A_D&A_D\\
\bottomrule
\end{array}
\]
The generic groups are given by the same table with $n=1$.
In the middle row Frobenius on the constants acts by an
odd permutation modulo $A_D$.
\end{theorem}

\subsection{Coprime orbits at infinity}

Let $K$ be any algebraically closed field of characteristic
$p$ containing $a\ne0$. Denote the group over $K(b)$ by
$\Gamma$. By~\eqref{eq:degree} and Section~\ref{sec:wild},
$-H_{a,b}$ is irreducible over $K(b)$, so $\Gamma$ is transitive.
A splitting group after extending the base field embeds in
$\Gamma$ by restriction. Indeed the new splitting field is
the compositum of the old one with the larger base field.

We first produce a subgroup with exactly two orbits of
lengths $q$ and $E$. Put $v=1/b$ and change the root
coordinate by $Z=X/(X-1)$. Over $K((v))$ we get
\[
 -v(X-1)^D H_{a,1/v}\big(X/(X-1)\big)
   =X^q(X-1)^E+vB(X),
\]
where $\deg B\le D$, $B(0)=a^{q+1}$ and $B(1)=1$.
These evaluations use the constant and leading terms of
$-H_{a,0}$. The leading coefficient is a unit in $K[[v]]$.
After making the polynomial monic, Hensel's lemma lifts the
two coprime factors $X^q$ and $(X-1)^E$. At $0$ and $1$,
respectively, the product has order one in $v$ and the other
factor is a unit. Thus each lifted factor is Eisenstein
after translation to its own root modulo $v$. Their degrees
give exactly the two local orbits.

It follows that $\Gamma$ is \emph{primitive}, meaning that the
only invariant partitions are the singletons and the one-part
partition. Indeed, all parts of an invariant partition have the
same size by transitivity. Project each local orbit to the set
of parts. If the two images are disjoint, the part size divides
both $q$ and $E$. Otherwise the images coincide and consist of
all parts. Each orbit then meets every part in the same number
of letters, so the number of parts divides both $q$ and $E$.
Use $\gcd(q,E)=1$. For $q=2$ the local orbits have sizes
two and one, giving a transposition. Transitivity now gives
$S_3$.

\subsection{A local subgroup with small support}

Suppose $q>2$. At $b=0$ the monic polynomial $-H_{a,b}$ has
$E$ simple roots and one root $\alpha$ of multiplicity $q$,
with $\alpha^q=a$. Hensel's lemma lifts the $E$ simple
roots to $K[[b]]$. The remaining monic factor, of degree $q$,
reduces to $(Z-\alpha)^q$. Its value at $\alpha$ has order
one in $b$, since $-H_{a,b}(\alpha)=ab$ and the other factors
are units there. Translating by $\alpha$ makes this factor
Eisenstein at $b$. Thus a subgroup fixes the $E$ lifted
roots pointwise and acts transitively on the remaining set
$S$ of size $q$.

Here is the double transitivity argument of Jordan
\cite[Section~2]{Jordan} in the form we need. Choose a
proper subset $T$ of maximum size on which some subgroup of
$\Gamma$ acts transitively while fixing the complement.
We have $|T|\ge q$. Two distinct translates of $T$ that
meet must cover the whole set, since the two corresponding
subgroups generate a transitive group on the union fixing
its complement. Some distinct translates must meet, for
otherwise they would give a nontrivial invariant partition.
Thus $2|T|>D$, so \emph{all} translates meet. Their
complements are pairwise equal or disjoint and again give
an invariant partition. By primitivity the complements
are singletons. A point stabilizer is therefore transitive
on all the other points.

Fix $i\in S$. For $g$ ranging over the stabilizer of $i$ in
$\Gamma$, double transitivity gives
\[
 \operatorname{average}_g |S\cap gS|
  =1+\frac{(q-1)^2}{D-1}=2-\frac1q .
\]
Some translate therefore meets $S$ only at $i$. Choose elements
$\sigma,\tau$ of the two corresponding subgroups which move $i$.
Their supports meet only there. The commutator
$\sigma\tau\sigma^{-1}\tau^{-1}$ cycles $i,\sigma(i),\tau(i)$
in this order and fixes every other point.

For clarity we show why this implies $A_D\subseteq \Gamma$.
The supports of the conjugates of this three-cycle cover all
pairs by double transitivity. Let $B$ be a maximal subset, of
size at least three, on which $\Gamma$ contains the alternating
group fixing the complement. If $B$ is proper, a conjugate
triple crosses from $B$ to its complement. If it contains two
points of $B$, conjugation by $A_B$ and inversion give all
three-cycles on those pairs of $B$ together with the new point.
Here $A_B$ is transitive on unordered pairs even for $|B|=3$.
These cycles and $A_B$ generate the alternating group on the
enlarged set. If the triple contains only $i\in B$, write
its cycle as $(i\,x\,y)$. Conjugation by $A_B$ gives
$(j\,x\,y)$ for another $j\in B$. Conjugating the latter
by $(i\,x\,y)$ gives $(j\,y\,i)$, reducing to the preceding
case. Both alternatives contradict maximality.

\subsection{Determining the sign}

For $q=2$ the transposition argument also gives the generic
geometric group by taking $K=\overline{\F_q(a)}$. This agrees
with the non-Galois cubic in \cite[Example~28.8]{BGV}. All
arithmetic groups in this case are therefore $S_3$. Suppose
now that $q>2$. For indeterminate $a$ the subgroup over
$\overline{\F_q(a)}(b)$ already contains $A_D$, by the
argument just given. Hence so does the group over $\kk(a,b)$.

In each characteristic under consideration the monic polynomial
$-H_{a,b}$ is the reduction of
\[
  f(Z)=Z R^{q-1}+b Z^q+a^q R,\qquad R=Z^q-a
\]
over $\mathbb Z[a,b]$. Write $z_1,\ldots,z_D$ for the roots
and put $V=\prod_{i<j}(z_i-z_j)$ and $A=(ab)^{(D-1)/2}$.
Over the integers the resultant with $R$ gives
\[
  \prod_i R(z_i)=(-1)^{Dq}(ab)^q,
\]
since $f$ takes the value $ab$ at every root of $R$.
In characteristic $p$ we have $f'=R^{q-1}$. It follows that
\begin{equation}\label{eq:sign}
  V^2=(-1)^{D(D-1)/2}\prod_i f'(z_i)
   =(-1)^{(D-1)/2}A^2
   \quad\text{in characteristic }p .
\end{equation}
For odd $p$ we have $D\equiv q\pmod4$. The square root of
$(-1)^{(D-1)/2}$ belongs to the algebraic closure of the
constants. It belongs to $L=\F_{q^n}$ unless $q^n\equiv3\pmod4$,
in which case adjoining it gives the quadratic constant
extension. A permutation changes the sign of $V$ precisely
when it is odd. With the alternating subgroup already obtained,
this proves the table in odd characteristic. The same argument
works for indeterminate $a$ and $n=1$.

Suppose $q\ge4$ is even. We give the sign calculation in detail,
using an integral lift as in the computation of Berlekamp's
discriminant~\cite[Section~2]{Carmon}. First we claim that in
$\mathbb Z[a,b]$ the discriminant satisfies
\begin{equation}\label{eq:eight}
     V^2\equiv (1+q)A^2\pmod8 .
\end{equation}
Indeed $D\equiv1\pmod4$, and before reduction
\[
 f'=R^{q-1}+q W,\qquad
 W=Z^{q-1}\big((q-1)Z R^{q-2}+b+a^q\big).
\]
Since $q^2$ is divisible by $8$, only the constant and linear
terms in $qW$ matter in the product of the derivatives. The
constant term is $A^2$ by the resultant. In the linear term
we need only the following computation modulo two. It gives
\[
 \sum_i W(z_i)\prod_{j\ne i}R(z_j)^{q-1}
  = A^2\sum_i\frac{W(z_i)}{f'(z_i)}=A^2 .
\]
For the last equality, the sum is the coefficient of $Z^{D-1}$
in $W$ by Lagrange interpolation. We have $\deg W=D-1$ and
leading coefficient $q-1\equiv1\pmod2$. The calculation uses the distinct roots in the splitting field
over $\F_2(a,b)$. It proves the congruence for the polynomial coefficients
and hence~\eqref{eq:eight}.

We explain how to divide by two \emph{before} reduction. Put
$V_+=\prod_{i<j}(z_i+z_j)$. This is a symmetric polynomial and
therefore an element of $\mathbb Z[a,b]$ upon substitution of the
coefficients of $f$. Its reduction modulo two is $A$, since
its square reduces to $A^2$. Consequently
\[
   C=\frac{A-V_+}{2}+\frac{V_+-V}{2}
\]
is integral as a polynomial in $a,b$ and the ordered roots.
In the second term the division is coefficientwise in formal
root variables. The identity
\[
    C^2-AC=(V^2-A^2)/4
\]
holds for ordered roots and reduces modulo two. For example,
it may be checked in the universal splitting algebra of $f$,
which is free over $\mathbb Z[a,b]$ by successive adjunction of
roots of monic polynomials. In the characteristic-two splitting
field, $\eta=C/A$ thus satisfies
\[
   \eta^2+\eta=
   \begin{cases}1 & q=4,\\0 & q\ge8.\end{cases}
\]
An even permutation fixes $\eta$ and an odd permutation sends it
to $\eta+1$, because it replaces $C$ by $A-C$ before reduction.
Both roots of the displayed equation belong to $\F_q$ in each
case. Thus every permutation in the arithmetic group is even. This completes the proof of
Theorem~\ref{th:groups}. \hfill$\square$

\section{The distribution of rational fiber sizes}\label{sec:limit}

Fix $q$, put $M=q^n$ and write
\[
 s_{a,b}=\#\{(x,y)\in\F_M^2:F_q(x,y)=(a,b)\}.
\]
We first count the targets with a specified fiber size on each
line $P=a\ne0$. The estimate is uniform even if $a$ varies
with $n$. It gives the same distribution on the full plane.

\begin{theorem}\label{th:limit}
Set
\[
 \rho_D=\sum_{j=1}^D\frac{(-1)^{j+1}}{j!},\qquad
 \epsilon_n=
 \begin{cases}
  0 & q=2,\\
  (-1)^n & q\equiv3\pmod4,\\
  1 & \text{otherwise}.
 \end{cases}
\]
For any $a\in\F_M^\times$ and $0\le s\le D$, put $k=D-s$.
As $n\to\infty$,
\begin{equation}\label{eq:distribution}
 \frac{\#\{b\in\F_M:s_{a,b}=s\}}{M}
 =\frac1{s!}\left(\sum_{i=0}^k\frac{(-1)^i}{i!}
  +\epsilon_n\frac{(-1)^k(1-k)}{k!}\right)
  +O_q(M^{-1/2}).
\end{equation}
The same formula holds for the proportion of targets
$(a,b)\in\F_M^2$ with $s$ preimages. In particular
\[
  \boxed{\displaystyle
  \frac{\# F_q(\F_M^2)}{M^2}
   =\rho_D-\epsilon_n\,\frac{D-1}{D!}
       +O_q(M^{-1/2}).}
\]
More generally, let $\lambda$ be a partition of $D$ and
write $\mathcal P_n$ for the full symmetric group if $q=2$,
and otherwise for the set of permutations of sign $\epsilon_n$.
For every $a\ne0$ the number of $b\in\F_M^\times$ for which
the degrees of the irreducible factors of $H_{a,b}$ form
$\lambda$ is
\[
 M\,\frac{\#\{\sigma\in\mathcal P_n:
      \text{the cycle lengths of }\sigma\text{ form }\lambda\}}
    {|\mathcal P_n|}+O_q(\sqrt M).
\]
\end{theorem}

\begin{proof}
We apply Cohen's distribution theorem for polynomial pencils
\cite[Theorem~1]{Cohen}. We spell out both the hypotheses and
the role of the constants. Over $L=\F_M$ write
\[
  f=-H_{a,0},\qquad g=Z^q,\qquad -H_{a,b}=f+bg .
\]
These are monic $f,g$ of degrees $D>q$, coprime since
$f(0)=-a^{q+1}\ne0$. Also
$(f/g)'=(Z^q-a)^{q-1}/Z^q$ is nonzero. Thus the pair
satisfies condition (2.1) of \cite{Cohen}, with parameter
$-b$. The error constant in that theorem depends only on
$D$. Removing $b=0$ changes each count by at most one.

Let $\Omega$ be the splitting field over $L(b)$ and
$L'=\Omega\cap\kk$. The restriction map to
$\operatorname{Gal}(L'/L)$ has kernel $G_a$ and is surjective.
Indeed $\Omega\cap\kk(b)=L'(b)$, since any finite intermediate
field of $\kk(b)/L(b)$ is obtained by extending the constants.
Now apply Galois correspondence and base change. Cohen's
theorem averages over those permutations in $G_{a,\rm ar}$
which restrict to a generator of $\operatorname{Gal}(L'/L)$.
By Theorem~\ref{th:groups} this quotient is trivial except in
the middle row of the table, where it has order two and its
nonidentity element corresponds to the odd permutations.
Thus the averaging set is exactly $\mathcal P_n$, proving the
assertion for the factor degrees.

For $b\ne0$ the number $s_{a,b}$ equals the number of linear
factors, hence corresponds to the number of fixed letters.
A permutation with exactly $s$ fixed letters is obtained by
choosing these letters and deranging the remaining $k=D-s$.
By inclusion--exclusion the number of derangements on $k$
letters is $k!\sum_{i=0}^k(-1)^i/i!$. The sum of their signs
is $(-1)^k(1-k)$. Indeed it is the determinant of the
$k$-by-$k$ matrix with zero diagonal and all other entries
one. For $k\ge1$ the eigenvalues are $k-1$ once and $-1$
with multiplicity $k-1$, and for $k=0$ the determinant is
one. Counting with the weight $1+\epsilon_n\operatorname{sgn}(\sigma)$
on $S_D$ and dividing by $D!$ therefore gives exactly the main
term of~\eqref{eq:distribution}. The number of partitions
depends only on $q$. Summing their errors and including $b=0$
proves that formula. Summing over $a\ne0$ and allowing at
most $M$ targets on $a=0$ gives the plane formula. Take the
complement of $s=0$ and use that $D$ is odd.
\end{proof}

For $q=3$ we have $D=7$. The limiting proportions for odd and
even $n$ differ by $2\cdot6/7!=1/420$. There is also a
distinction between varying the exponents and extending the
field. Proposition~\ref{pr:count} gives proportion tending
to one as $q$ grows on the defining fields. For fixed $q$
we have just computed the limits along each parity of $n$.
As $q$ then grows, these limits tend to $1-e^{-1}$.

\subsection{An exact count of collisions}

We now count ordered pairs directly. For $a\ne0$ write $z,wz$
for two distinct admissible roots, $w\ne0,1$, and put
\[
  u=a/z^q-1,\qquad u'=(u+1)/w^q-1 .
\]
By~\eqref{eq:elim} the value of $b$ at $z$ is
$a^q u-z^E u^{q-1}$. Its value at $wz$ is obtained by
replacing $z,u$ with $wz,u'$. Equating them and using
$a=z^q(u+1)$ gives
\begin{equation}\label{eq:ordered}
 z^{2q-1}=
 \frac{u^{q-1}-\big((u+1-w^q)/w\big)^{q-1}}
  {(1-w^{-q})(u+1)^{q+1}} .
\end{equation}
Here $q^2-E=2q-1$. Conversely, if
$zw(w-1)(u+1)uu'\ne0$, these formulas recover $a,b$ and
both affine points, including when $b=0$.

\begin{proposition}\label{pr:moment}
Let $M=q^n$, $\delta=\gcd(E,M-1)$ and suppose that
$\gcd(2q-1,M-1)=1$. Write $s_{a,b}$ for the number of
preimages of $(a,b)$ in $\F_M^2$. Then
\[
 \sum_{a,b\in\F_M}s_{a,b}(s_{a,b}-1)
   =M^2+(2q+\delta-5)M+2 .
\]
\end{proposition}

\begin{proof}
The left side counts ordered pairs of distinct source points
with the same image. We first consider $a\ne0$.
For each $w\in\F_M\setminus\{0,1\}$, first exclude
$u=-1,0,w^q-1$. These three values are distinct. We must also
exclude the zeros of the numerator, since $z$ must be nonzero.
Every remaining $u$ determines a unique $z$ by the coprimality
hypothesis, hence one ordered pair.

Factoring the difference of $(q-1)$st powers in the
numerator gives the zeros
\[
    u=\frac{c(1-w^q)}{w-c},\qquad
    c\in\F_q^\times,\quad c\ne w .
\]
They are distinct since $c\mapsto c/(w-c)$ is injective.
If $w\in\F_q^\times$ the factor at $c=w$ is a nonzero
constant. None of
the zeros equals $0$ or $w^q-1$. One equals $-1$ precisely
when $w^E=1$, by substitution. Thus summing the number
of allowed $u$ over $w$ gives
\[
     (M-2)(M-q-2)+(q-2)+(\delta-1).
\]

For $a=0$ the origin contributes no pair. For $b\ne0$ the
fiber contains $(0,b)$, a further $q-1$ points when $-b$ is
a $(q-1)$st power, and a further $\delta$ when it is an
$E$th power. The second power subgroup is contained in
the first. The contribution is
\[
  \frac{M-1}{q-1}q(q-1)
  +\frac{M-1}{\delta}
   \big((q+\delta)(q+\delta-1)-q(q-1)\big).
\]
Adding the two expressions proves the claim.
\end{proof}

For $n=1$ the result is $(2q-1)(2q-2)$, as required by the
single multiple rational fiber. For $q=2$ and odd $n$ it
is $M^2+2$, agreeing with Theorem~\ref{th:binary}.

\subsection{The degree-seven example}

Here $D=7$, and the two limits in Theorem~\ref{th:limit} are
$19/30$ for odd $n$ and $53/84$ for even $n$. All rows count the same map $F_3$, with geometric degree seven.
The last column counts completely split fibers. Its zeros
for odd $n$ follow from the sign calculation. Away from the axes the discriminant in~\eqref{eq:sign}
specializes to a nonsquare for odd $n$, so Frobenius is odd.
On $a=0$ we have at most $3+\gcd(4,M-1)=5$ points for odd
$n$, and on $b=0$ at most four by Section~\ref{sec:fibers}.
\[
\begin{array}{@{}rrrrr@{}}
\toprule
 n&M=3^n&\#F_3(\F_M^2)&\text{Proportion}&\#\{s_{a,b}=7\}\\
\midrule
 1&3&5&0.55555556&0\\
 2&9&49&0.60493827&2\\
 3&27&456&0.62551440&0\\
 4&81&4\,091&0.62353300&20\\
 5&243&37\,367&0.63281343&0\\
 6&729&335\,163&0.63066832&366\\
 7&2\,187&3\,028\,828&0.63325269&0\\
 8&6\,561&27\,171\,941&0.63121976&18\,470\\
 9&19\,683&245\,362\,899&0.63332453&0\\
 10&59\,049&2\,199\,982\,549&0.63094883&1\,396\,286\\
 11&177\,147&19\,874\,639\,966&0.63333234&0\\
 12&531\,441&178\,198\,257\,231&0.63094767&112\,329\,150\\
\bottomrule
\end{array}
\]
For the computation, treat $a=0$ by the two power subgroups
in the preceding proof. When $a\ne0$, use $u=a/z^3-1$.
The allowed $u$ range exactly over $\F_M\setminus\{0,-1\}$.
Since $z^3=a/(u+1)$, the earlier expression for $b$ gives
\[
   b/a^3=u-c\,\frac{u^2}{(u+1)^{4/3}},
   \qquad c=a^{-5/3}.
\]
Here exponent $1/3$ means the inverse of Frobenius. Count
the multiplicities of these values for each $c$. Each fifth
power in $\F_M^\times$ occurs as $c$ for exactly
$\gcd(5,M-1)$ choices of $a$. Conjugate values of $c$ have
identical multiplicity counts, since cubing permutes both
the arguments and the values. This reduces the last row
to $8\,927$ representative values of $c$. The table illustrates
the theorem and is independent of its proof.

\section{An integral obstruction to lifting in fixed degree}\label{sec:strong}

Maubach and Rauf~\cite[Definitions~3.1--3.3]{MR} impose a system of
coefficient equations in their definition of a \emph{strong
Keller map}. For every $q$ we can read off a violation of
one of these equations from the leading form of $Q$.

Fix a total degree bound $N>1$. Write a universal pair with
identity affine part and undetermined coefficients up through
degree $N$. Let $\mathbf c$ denote these coefficients. The
coefficients of its Jacobian determinant minus one generate an
ideal $I_N$ of $\mathbb Q[\mathbf c]$. The equations at degree
$N$ in the cited definition are the elements of
\[
     J_N=\sqrt{I_N}\cap\mathbb Z[\mathbf c].
\]
A map of degree $N$ must satisfy all of them after reduction
to its ground field to be strong Keller. The order of these
operations matters. We will construct an element of $J_N$
taking the value one on the example.

\begin{theorem}\label{th:strong}
Let $H$ be the homogeneous part of degree $N$ of the second
entry of a plane polynomial map of degree $N$ with identity
affine part. If $H$ is a nonzero multiple of $X^uY^v$ with
$u,v>0$ and $\gcd(u,v)=1$, the map fails the degree-$N$
coefficient equations above. In particular every map
$F_q$ of~\eqref{eq:formula} fails them.
\end{theorem}

\begin{proof}
First work over $\overline{\mathbb Q}$ at a zero of $I_N$.
If $H\ne0$, it must be a proper power up to a scalar.
Indeed let $G$ be the top form of the other entry, of degree
$d\le N$. The leading Jacobian of $G,H$ is zero because
$d+N-2>0$. In the coordinate $s=Y/X$, writing
$g=G(1,s)$ and $h=H(1,s)$ gives
\[
     d g h'-N g'h=0.
\]
Thus $g^N/h^d$ has zero derivative and is constant. If
$d=N$, subtract a scalar multiple of the second entry from
the first to lower $d$, preserving the determinant. The
new entry is still nonconstant. Apply the calculation again
with $d<N$. From $G^N=\gamma H^d$ with $\gamma\ne0$,
every root multiplicity of $H$ is divisible by
$N/\gcd(N,d)>1$.

We next produce an integral equation detecting the proposed
monomial. Let $N=u+v$ and use a formal
factorization
\[
   H=\prod_{i=1}^N(\alpha_i X+\beta_iY)
   =\sum_{j=0}^N h_j X^{N-j}Y^j .
\]
Define
\begin{equation}\label{eq:separate}
 \Phi_{u,v}=
 \sum_{\substack{I\subseteq\{1,\ldots,N\}\\ |I|=u}}
 \Big(\prod_{\substack{i\in I\\j\notin I}}
  (\alpha_i\beta_j-\alpha_j\beta_i)\Big)
 \Big(\prod_{i\in I}\alpha_i^u\Big)
 \Big(\prod_{j\notin I}\beta_j^v\Big).
\end{equation}
The expression is symmetric in the pairs and homogeneous of
degree $N$ in each pair. We justify that it is an integer
polynomial in $h_0,\ldots,h_N$, homogeneous of degree $N$.
Set all $\alpha_i=1$. The resulting symmetric polynomial
in the $\beta_i$ has degree at most $N$ in each variable.
The usual elimination of its leading monomial expresses it
in the elementary symmetric functions $e_j$ with at most
$N$ factors in each product. Indeed, for lexicographic
leading exponents $\lambda_1\ge\cdots\ge\lambda_N$, subtract
the leading coefficient times
\[
    e_1^{\lambda_1-\lambda_2}\cdots
    e_{N-1}^{\lambda_{N-1}-\lambda_N}e_N^{\lambda_N}.
\]
This has exactly $\lambda_1\le N$ factors and introduces
no larger individual degree. To restore the $\alpha_i$,
replace $e_j$ by $h_j/h_0$ and multiply by $h_0^N$.
No denominator remains. This is a polynomial identity
over $\mathbb Z$, so it holds also at $h_0=0$.

If $H$ is a power of exponent $\ell>1$ up to a scalar,
then $\ell\mid N$ and every proportionality class of its
linear factors has size divisible by $\ell$. Since
$\gcd(u,N)=1$, each subset $I$ in~\eqref{eq:separate}
splits some class. The corresponding determinant vanishes.
At $H=0$ the equation vanishes by homogeneity.
The Nullstellensatz therefore gives
$\Phi_{u,v}\in J_N$ after substituting the universal
coefficients. For $H=X^uY^v$ precisely one
summand survives, obtained by choosing all $X$ factors.
Indeed $u,v$ are both positive, so a $Y$ factor in $I$ or
an $X$ factor outside $I$ gives zero. The surviving term is
one. A nonzero scalar multiple gives that scalar
to the power $N$.

For~\eqref{eq:formula} the affine part is the identity.
The highest term of $Q$ comes from $t z^{q(q-1)}$ and equals
\[
     x^{q^3}y^{q^2-q+1}.
\]
Its degree $N=q^3+q^2-q+1$ exceeds $\deg P=q(q+2)$,
and $\gcd(q^3,q^2-q+1)=1$. The preceding equation
therefore takes value one.
\end{proof}

In particular no determinant-one pair of degree at most $N$ over
a characteristic-zero integral domain can reduce to this example.
Indeed, over the fraction field the same argument forces
$\Phi_{u,v}=0$, even if the affine part is arbitrary. The
identity then holds over the domain and survives reduction,
contradicting the value one. This argument leaves open the
case of a higher-degree lift whose leading terms disappear on
reduction.

The degree restriction is essential even over $\mathbb Q$.
Write $X^uY^v$ as a linear combination of $(X+tY)^N$ for $N+1$
distinct rational $t$ by Vandermonde interpolation. For each summand
$c(X+tY)^N$ use the shear
\[
 (X,Y)\longmapsto(X,Y)+c(-t,1)(X+tY)^N .
\]
It fixes $X+tY$ and has determinant one. In the composition the
terms of degree $N$ add since $N>1$. The second component has degree-$N$ part $X^uY^v$.
By Theorem~\ref{th:strong} the composition must have degree
greater than $N$.

\section{Lifting without a fixed degree bound}\label{sec:lift}

Can a plane pair lift to every finite precision if the degrees
can grow? We answer this question for every determinant-one
pair. The existence of one polynomial lift to characteristic zero
of some finite degree is a separate issue.

The number of available coordinates matters. After adjoining
one variable, a compatible lift is automatic.
Indeed, for any integral representative $G$ of a determinant-one
map modulo $p$, write $\det\Jac G=1+pH$. The pair consisting
of $G$ and the extra coordinate
\[
     Z\sum_{i=0}^{m-1}(-pH)^i
\]
has block triangular Jacobian of determinant $1-(-pH)^m$.
It reduces to the original map times the identity modulo $p$,
and the lifts are compatible as $m$ increases. We now keep
exactly two variables and give the obstruction and a converse.

\subsection{The finite test}

Let $\mathcal O$ be a complete discrete valuation ring of
characteristic zero with uniformizer $p$ and residue field $k$
of characteristic $p$. For the maps in this paper one may take
$\mathcal O=\mathbb Z_p$ and $k=\F_p$. Fix
$(\bar A,\bar B)\in k[x,y]^2$ of determinant one and degrees
$d_1,d_2$. A lift to precision $m\ge1$ is a polynomial pair
over $\mathcal O/p^m\mathcal O$ reducing to $(\bar A,\bar B)$
with determinant one as a polynomial identity. Write $A_{ij}$
for the coefficient of $x^iy^j$ in $A$, and likewise for $B$.

For $a,b\ge1$ and $g=\gcd(a,b)$ set
\begin{equation}\label{eq:div}
 \mathcal C_{a,b}(A,B)=
 \sum_{i=0}^a\sum_{j=0}^b
  \left(\frac{b}{g}i-\frac{a}{g}j\right)
  A_{ij}B_{a-i,b-j}-{\bf1}_{a=b=1}.
\end{equation}
The divisions are in the integers, before passing to the
coefficient ring. For $J(A,B)=A_xB_y-A_yB_x$ we have
\begin{equation}\label{eq:univ}
 [x^{a-1}y^{b-1}]\big(J(A,B)-1\big)
    =g\,\mathcal C_{a,b}(A,B)
\end{equation}
over every ring. Indeed $i(b-j)-j(a-i)=bi-aj$.
Only the indices with $p\mid g$ can impose a new condition
on the residue pair.

\begin{theorem}\label{th:lift}
With the above hypotheses, a lift to precision $m$ exists
if and only if
\begin{equation}\label{eq:criteria}
 \mathcal C_{a,b}(\bar A,\bar B)=0
 \quad\text{whenever}\quad a+b\le d_1+d_2,\quad
     p^m\nmid\gcd(a,b).
\end{equation}
For $m\ge2$ we can take the degrees at most
\[
    d_i+(2m-3)(d_1+d_2-2),\qquad i=1,2 .
\]
The following conditions are equivalent.
\begin{enumerate}[label=\textup{(\alph*)}]
\item All the divided coefficients~\eqref{eq:div} vanish
on the residue pair.
\item A polynomial lift exists for every $m$, even if one
does not initially require compatibility.
\item There is a determinant-one lift in
$\mathcal O\langle x,y\rangle^2$, with restricted
power series in each coordinate.
\end{enumerate}
For these three conditions it suffices to test one precision
$m_0$, the smallest positive integer with $2p^{m_0}>d_1+d_2$.
\end{theorem}

A series is restricted if modulo each $p^m$ only finitely
many of its coefficients are nonzero. Thus the lift in (c)
gives compatible polynomial lifts for all $m$.

\begin{proof}
\emph{Necessity.} Apply~\eqref{eq:univ} to any proposed lift.
When $v_p(g)<m$, the divided coefficient must be zero modulo
$p^{m-v_p(g)}$, hence zero after reduction to $k$.
This argument puts no bound on the degree of the lift.
On the residue pair the coefficients with $a+b>d_1+d_2$ vanish
automatically. Since $2g\le a+b$, precision $m_0$ tests all
remaining coefficients.

\emph{Sufficiency.}
Choose lifts $A,B$ of the same degrees over $\mathcal O$.
Put $\lambda_{a,b}=\max(0,m-v_p(g))$. At stage $s$, starting
at $s=1$, require
\[
 \mathcal C_{a,b}(A,B)\equiv0\pmod{p^{\min(s,\lambda_{a,b})}} .
\]
The hypothesis is exactly the initial condition. At $s=m$ we
obtain determinant one modulo $p^m$ by~\eqref{eq:univ}.

To go from $s$ to $s+1$, add $p^s(U,V)$ to the current pair.
Since $2s\ge s+1$, only the linear change of each divided
coefficient matters. Let $D\mathcal C_{a,b}[U,V]$ denote the
coefficient of $\epsilon$ upon adding $\epsilon(U,V)$.
Put $S=B_yU-A_yV$ and $T=-B_xU+A_xV$. Then
\begin{equation}\label{eq:iterate}
 D\mathcal C_{a,b}[U,V]=
 \frac ag [x^a y^{b-1}]S+\frac bg [x^{a-1}y^b]T .
\end{equation}
Indeed the linear change of the determinant is $S_x+T_y$.
Apply~\eqref{eq:univ} and cancel $g$ over the integers before
reduction. Modulo $p$, the matrix taking $(U,V)$ to $(S,T)$
has determinant one. Thus we may prescribe $S,T$ freely over $k$.

For $s<\lambda_{a,b}$ prescribe the right hand side of
\eqref{eq:iterate} to be $-\mathcal C_{a,b}(A,B)/p^s$ modulo $p$.
One of $a/g,b/g$ is a unit, and the corresponding coefficient
occurs in no other equation. There are finitely many nonzero
requests. Set unused coefficients to zero and lift $U,V$
coefficientwise. This gives the required congruences at $s+1$.

When (a) holds, correct every index at every step, with no final
precision $m$. Each step changes the pair by a multiple of $p^s$.
Completeness gives a restricted limit, and differentiation commutes
with reduction at every precision. This proves (c), which implies
(b). Necessity at $m_0$ gives (a). The degree bound follows from
the calculation in Theorem~\ref{th:many} with initial precision one.
\end{proof}

\paragraph{Sharpness of the precision.}
For $e\ge1$ put $L=p^e$ and consider
$(x+x^L y^{L-1},y)$ modulo $p$. Its displayed integral
representatives have determinant $1+L x^{L-1}y^{L-1}$, so
they already work to precision $e$. Yet
$\mathcal C_{L,L}=1$, and no lift exists to precision $e+1$.
Here $d_1+d_2=2L$ and $m_0=e+1$. Thus an obstruction can
first occur at the last precision in the theorem.

\subsection{Application to the family}

\begin{corollary}\label{co:lifts}
For $q=2$ the map $F_q$ does not lift even modulo four.
For every $q>2$ it has a restricted determinant-one lift
over $\mathbb Z_p$ and compatible polynomial lifts to all
finite precisions. Nevertheless no lift to a characteristic-zero
polynomial pair can preserve its maximum degree.
\end{corollary}

\begin{proof}
For $q=2$ the terms through degree three are $(x+x^2y,y)$.
They give $\mathcal C_{2,2}=1$, so the coefficient of $xy$
in the lifted Jacobian is $2$ modulo four.
Indeed the only contributing product is $P_{21}Q_{01}$.
The identity~\eqref{eq:univ} rules out even a formal power
series lift of constant determinant to a characteristic-zero
domain with this reduction.

Suppose $q>2$. In~\eqref{eq:formula} the exponent vectors
of the monomials have the following possible residues modulo $q$.
\[
 P\quad\{(1,0),(0,1),(0,0)\},\qquad
 Q\quad\{(0,1),(1,0)\}.
\]
This follows since $z^q$ and $z^{q(q-1)}$ have both exponents
divisible by $q$. Only terms with $p\mid a$ and $p\mid b$ require
attention in~\eqref{eq:div}. For odd $p$ none of the sums of
the displayed vectors is zero modulo $p$. When $p=2$ we have
$4\mid q$. The only possible sums zero modulo two are
$(0,2)$ and $(2,0)$ modulo $q$. In the first case $4\mid a$,
$b\equiv2\bmod4$ and $4\mid i$. Then $v_2(g)=1$ and
$(b/g)i-(a/g)j$ is even. In the second case interchange
the two exponent coordinates. Thus every divided coefficient
vanishes. Apply Theorem~\ref{th:lift} for existence and
Theorem~\ref{th:strong} for the degree restriction.
\end{proof}

\subsection{Persistence of collisions}

\begin{proposition}\label{pr:hensel}
Let $\mathcal O$ be as above with residue field $\F_q$.
For any determinant-one polynomial lift of $F_q$ to precision
$m$, every point over $(a,b)\in\F_q^2$ lifts uniquely to a
preimage of any specified lift of $(a,b)$ modulo $p^m$.
In particular the number of values on
$(\mathcal O/p^m\mathcal O)^2$ is
\[
     q^{2(m-1)}\big((q-1)^2+1\big).
\]
The same uniqueness holds over $\mathcal O$ for a restricted
lift, with a specified target point in $\mathcal O^2$.
\end{proposition}

\begin{proof}
Suppose a solution is given modulo $p^s$ with $1\le s<m$.
Choose a representative $v$ and write a possible next
solution as $v+p^s h$ with $h$ taken modulo $p$. If the
lifted pair is $G$ and the prescribed target is $w$, Taylor
expansion modulo $p^{s+1}$ gives the linear system
\[
     \Jac F_q(\bar v)\,h
      =\frac{w-G(v)}{p^s}\pmod p .
\]
Its determinant is one. This proves the assertion by induction.
Each attained residue value has $q^{2(m-1)}$ lifts and every
one occurs. Apply Proposition~\ref{pr:count}. For restricted
series the polynomial reductions at all precisions are
compatible, and completeness gives the last assertion.
\end{proof}

For $q>2$, a restricted lift over $\mathcal O$ with residue field
$\F_q$ has $2q-1$ preimages over each target reducing to $(0,-1)$.
Over $\mathbb Z_p$ the count is $2p-1$, since the two lines in
Proposition~\ref{pr:count} each have $p$ points over $\F_p$ and
meet in one point.

\subsection{A uniform degree bound and the plane conjecture}
If there were a uniform bound on the degrees of polynomial
lifts over $\mathbb Z/p^m\mathbb Z$ for all $m$, even without
compatibility, there would be a polynomial lift over $\mathbb Z_p$.
Indeed the coefficient vectors of bounded degree belong to a
compact finite product of copies of $\mathbb Z_p$. The
congruences give nested nonempty closed subsets, whose
intersection gives such a pair. The converse follows by
reduction. Any such polynomial lift would yield a counterexample
over $\mathbb C$. Lift the two colliding prime-field points
to the same prescribed target, then embed the field generated
over $\mathbb Q$ by the finitely many coefficients and point
coordinates into $\mathbb C$. One can send a transcendence
basis to algebraically independent complex numbers and extend
over the finite algebraic part. The determinant and the
collision persist. Theorem~\ref{th:lift} supplies a bound
growing with $m$. Whether a uniform bound exists for any of
these examples with $q>2$ remains open here.

\begin{proposition}\label{pr:degree-lift}
If $G=(A,B)$ over $\mathbb Z_p$ is a polynomial lift of $F_q$,
its geometric degree over $\mathbb Q_p$ is at least $D$.
The same holds after embedding the field of coefficients in
$\mathbb C$.
\end{proposition}

\begin{proof}
In the residue field, $1,z,\ldots,z^{D-1}$ are linearly
independent over $\F_p(P,Q)$ by Section~\ref{sec:field}.
Take the same integral polynomial $z=x(x+x^q y)$ upstairs.
A dependence over $\mathbb Q_p(A,B)$ would give
\[
     \sum_{j=0}^{D-1} C_j(A,B) z^j=0
\]
for polynomials $C_j$ with coefficients in $\mathbb Z_p$,
at least one coefficient a unit. Indeed clear denominators
and divide out the common power of $p$. Reducing modulo $p$
gives a nontrivial dependence, since $P,Q$ are algebraically
independent. The same argument with just $C_0$ proves
algebraic independence of $A,B$. This proves the lower bound.

For the last statement fix any degree bound for the $C_j$.
The putative relation is a finite homogeneous linear system
over the field generated by the coefficients of $A,B$.
Its rank is unchanged by field extension or by an embedding.
Thus no such relation exists after embedding, for any bound.
\end{proof}

\subsection{Dependence on the choice of lift}
The construction in Theorem~\ref{th:lift} allows choices of
coefficient representatives and of corrections. The following
observation describes the freedom to change the resulting lift.

\begin{proposition}\label{pr:reparam}
Let $R$ be $(\mathcal O/p^m\mathcal O)[x,y]$ or
$\mathcal O\langle x,y\rangle$. If two pairs $G,H\in R^2$
of determinant one have the same reduction modulo $p$, there
is a unique $U\in R^2$ with
\[
       U\equiv(x,y)\pmod p,\qquad G\circ U=H .
\]
Substitution by $U$ is an automorphism of $R$ of determinant one.
\end{proposition}

\begin{proof}
Work first modulo $p^m$. The identity is the required solution
modulo $p$. Given a solution modulo $p^s$, choose a representative
$U_s$ and write the next solution as $U_s+p^s W$. Taylor
expansion gives the equation in $k[x,y]^2$
\[
      \Jac\bar G(x,y)\,W
                =\frac{H-G\circ U_s}{p^s}\pmod p .
\]
The matrix has determinant one in the polynomial ring, so there
is exactly one correction modulo $p$. This proves existence and
uniqueness. The solution $V$ with $G,H$ interchanged satisfies
$G\circ U\circ V=G$. Uniqueness for the pair $G,G$ gives
$U\circ V=(x,y)$, and similarly $V\circ U=(x,y)$. The chain
rule gives $\det\Jac U=1$. For restricted series, reduce to
each finite precision. Uniqueness makes the solutions and their
inverses compatible, and substitution commutes with reduction.
\end{proof}

Thus, for $q>2$, the uniform degree question asks whether a
change of the source coordinates of this kind can make the
restricted lift of $F_q$ polynomial. The proposition does
not imply that every prescribed finite lift extends to the next
precision. For instance, the pair
\[
                   (x+p x^p y^{p-1},y)\pmod {p^2}
\]
lifts the identity and has determinant one modulo $p^2$.
Any continuation has $\mathcal C_{p,p}\equiv p\pmod{p^2}$,
so~\eqref{eq:univ} precludes determinant one modulo $p^3$.
The identity itself lifts to every precision.

\section{The lifting criterion in arbitrary dimension}\label{sec:many}

How far can a prescribed lift be continued? Keep $\mathcal O,k,p$
as in Section~\ref{sec:lift}. Here $n$ counts variables and $r\ge1$
is the initial precision. A lift to precision $m\ge r$ must agree
coefficientwise with the given map modulo $p^r$.

Write
$A_i=\sum_\nu A_{i,\nu}x^\nu$. For $\alpha\in\mathbb Z_{>0}^n$ set
$g_\alpha=\gcd_i\alpha_i$, $v_\alpha=v_p(g_\alpha)$ and
$\mathbf1=(1,\ldots,1)$. Define
\begin{equation}\label{eq:ndiv}
 \mathcal C_\alpha(A)=
 \sum_{\nu_1+\cdots+\nu_n=\alpha}
  \frac{\det(\nu_1,\ldots,\nu_n)}{g_\alpha}
  \prod_{i=1}^n A_{i,\nu_i}-{\bf1}_{\alpha=\mathbf1}.
\end{equation}
The $\nu_i$ are nonnegative exponent rows. Replacing the first
row by their sum proves integrality. By multilinearity
\[
 [x^{\alpha-\mathbf1}](\det\Jac A-1)=g_\alpha\mathcal C_\alpha(A).
\]
In dimension two this recovers~\eqref{eq:div}--\eqref{eq:univ}.

\begin{theorem}\label{th:many}
Let $F$ be a polynomial map in $n\ge1$ variables over
$\mathcal O/p^r\mathcal O$ with $\det\Jac F=1$. Put
$d_i=\deg F_i$, $D_0=\sum_i d_i$, $H=D_0-n$ and
\[
 M(F)=\min_{\substack{|\alpha|\le D_0\\\mathcal C_\alpha(F)\ne0}}
 \big(v_\alpha+v_p(\mathcal C_\alpha(F))\big),
 \qquad \min\varnothing=\infty .
\]
Here the valuation of a nonzero residue class is that of any
representative. A determinant-one polynomial lift of $F$ to
precision $m\ge r$ exists exactly when $m\le M(F)$. For $m>r$
component $i$ can be taken of degree at most
\[
  d_i+H\begin{cases}2m-3 &r=1,\\ m-r &r\ge2.\end{cases}
\]
A lift to precision $r+\lfloor\log_p(D_0/n)\rfloor$ implies
$M(F)=\infty$ and compatible lifts of $F$ at all precisions.
\end{theorem}

For $r=1$ the test requires $\mathcal C_\alpha(F)=0$ if
$v_\alpha<m$. The displayed lift after Proposition~\ref{pr:reparam}
has $M(F)=2$, whereas the identity has $M(F)=\infty$. Adjoining
an identity coordinate always gives $M=\infty$, since then each
contributing exponent sum has last entry one.

\begin{proof}
\emph{Necessity.} For an integral representative $A$ of a lift
and any $\alpha$ with $\mathcal C_\alpha(F)\ne0$, we have
$v_p(\mathcal C_\alpha(A))=v_p(\mathcal C_\alpha(F))$.
Thus $m\le v_p(g_\alpha\mathcal C_\alpha(A))$.
Only $|\alpha|\le D_0$ can contribute. Since $ng_\alpha\le D_0$
there, every finite $M(F)$ is strictly less than
$r+\lfloor\log_p(D_0/n)\rfloor$.

\emph{Linearization.} Put $J_A=(\partial_j A_i)_{ij}$ and
$W=(\operatorname{adj}J_A)U$. The linear change of $\det J_A$
in direction $U$ is $\operatorname{div} W$. Indeed, replacing
each $\dd A_i$ in turn by $\dd U_i$ in $\bigwedge_i\dd A_i$
and adding gives the differential of
\[
 \sum_i(-1)^{i-1}U_i\bigwedge_{k\ne i}\dd A_k
   =\sum_j(-1)^{j-1}W_j\bigwedge_{k\ne j}\dd x_k ,
\]
by cofactor expansion, with factors in increasing order.
Consequently, writing $e_j$ for the $j$th coordinate vector,
\[
 D\mathcal C_\alpha(A)[U]
 =\sum_j\frac{\alpha_j}{g_\alpha}
       [x^{\alpha-\mathbf1+e_j}]W_j .
\]
We cancel $g_\alpha$ over the universal integer polynomial ring.
Over $k$ at $\bar F=F\bmod p$, we may prescribe $W$ freely by
taking $U=J_{\bar F}W$. For each $\alpha$ choose a $j$ with
$p\nmid\alpha_j/g_\alpha$. The indicated coefficient in $W_j$
occurs in no other row. Thus we can realize arbitrary finitely
supported values of the linearized equations.

\emph{Continuation.} Fix $r\le m\le M(F)$, permitting $m=\infty$.
Put $b_\alpha=\max(0,m-v_\alpha)$, with $b_\alpha=\infty$ for
infinite $m$. Start with representatives $A_r$ of $F$ of the
same degrees. At precision $s\ge r$ maintain
\[
   \mathcal C_\alpha(A_s)\equiv0\pmod{p^{\min(s,b_\alpha)}} .
\]
This holds initially by the definition of $M(F)$. For $s<m$
prescribe $-\mathcal C_\alpha(A_s)/p^s\bmod p$ in the linearized
equations when $s<b_\alpha$ and zero elsewhere. Set all unused
coefficients of $W$ to zero. Lift $U$ without increasing its support
and set $A_{s+1}=A_s+p^sU$. Taylor expansion modulo $p^{s+1}$ proves the induction since $2s\ge s+1$. At finite $m$ multiplication by $g_\alpha$
gives determinant one modulo $p^m$. For $m=\infty$ the compatible
reductions give a restricted limit.

\emph{Degrees.} Put $w(s)=2s-1$ for $r=1$ and $w(s)=s-r+1$ for
$r\ge2$. Suppose each earlier correction at step $t<s$ has
component degrees at most $d_i+w(t)H$. Expand~\eqref{eq:ndiv}
using $A_s=A_r+\sum_{t=r}^{s-1}p^t U^{(t)}$. A term using $k$
corrections at indices $t_1,\ldots,t_k$, with repetitions allowed,
matters modulo $p^{s+1}$ only if $\sum t_i\le s$. Then
\[
    |\alpha|-n\le H\big(1+\textstyle\sum_i w(t_i)\big)\le H w(s).
\]
For $k=0,1$ this follows from $w(s)\ge1$ and strict increase.
For $k\ge2$ use $1+2s-k\le2s-1$ when $r=1$, and
$1+s-k(r-1)\le s-r+1$ otherwise. Thus $\deg W_j\le Hw(s)+1$.
Multiplication by $J_{\bar F}$ gives the required bound for
$U^{(s)}_i$. For finite $m>r$ take $s=m-1$.
\end{proof}

\paragraph{Sharpness.}
For $L=p^e$, $e\ge1$, add $p^{r-1}x_1^L\prod_{i>1}x_i^{L-1}$
to the first coordinate of the identity. Then $D_0=nL$ and
the only nonzero divided coefficient is $p^{r-1}$ at $(L,\ldots,L)$.
Thus $M(F)=r+e-1$, one short of the test precision.

\paragraph{Relation to earlier divisibility tests.}
For $r=1$ and ordinary representatives $A$ over the Witt vectors
of a finite field, our condition at precision $m$ is precisely
$m$-degeneracy in the sense of Mittmann, Saxena and Scheiblechner
\cite{MSS} applied to $x_1\cdots x_n(\det J_A-1)$. At $x^\alpha$
the required divisibility is by $p^{\min(v_\alpha+1,m)}$.
Their algebraic independence criterion uses an additional
factor in the Witt--Jacobian polynomial. Here the divided equations
allow us to construct a lift with a prescribed determinant.

\subsection*{Computational verification}
The supplementary programs play no role in the proofs.
Direct evaluation agrees with the fiber equations for all
92 pairs $(q,n)$ with $q^n\le256$. The gcd count of
Section~\ref{sec:extensions} passes a separate test on
$77\,314$ targets. Scaling by fifth powers and reconstruction
from~\eqref{eq:return} give identical counts for all eight
multiplicities through $n=12$ in Section~\ref{sec:limit}.

Of the $16\,384$ binary pairs of degree at most three with
identity affine part, $160$ have determinant one and $64$ lift
modulo four. Of the pairs $(x+2U,y+2V)$ with binary $U,V$
supported in degrees two and three, $1\,024$ have determinant one
modulo four and $512$ continue modulo eight. To check this last
count, write the determinant as $1+4B$. A correction $4(S,T)$
changes $B$ modulo two by $S_x+T_y$. Such sums are exactly the
polynomials with no monomial of odd degree in both variables.

\end{document}